\documentclass[a4paper,fleqn]{cas-sc}

\usepackage{amscd}
\usepackage{amsmath}
\usepackage{amssymb}
\usepackage{amsthm}
\usepackage{graphicx}
\usepackage[all]{xy}
\usepackage{kotex}
\usepackage{color}
\usepackage{enumerate}

\theoremstyle{plain}
\usepackage{nameref}
\newtheorem{Theorem}{Theorem}[section]
\newtheorem{Lemma}[Theorem]{Lemma}
\newtheorem{Prop}[Theorem]{Proposition}

\newtheorem*{Theorem*}{Theorem}

\usepackage[numbers]{natbib}

\def\tsc#1{\csdef{#1}{\textsc{\lowercase{#1}}\xspace}}
\tsc{WGM}
\tsc{QE}

\numberwithin{equation}{section}

\newcommand{\R}{\mathbb{R}}
\newcommand{\eps}{\varepsilon}

\allowdisplaybreaks[0]
\makeatletter\@beginparpenalty=10000\makeatother
\ExplSyntaxOn
\cs_set:Npn \__first_footerline:
  {
    \group_begin:
    \small \sffamily
    \__short_authors: :~
    { \rmfamily \itshape Preprint~submitted~to~Mathematical~Methods~in~the~Applied~Sciences }
    \group_end:
  }
\ExplSyntaxOff

\begin{document}
\let\WriteBookmarks\relax
\def\floatpagepagefraction{1}
\def\textpagefraction{.001}

\shorttitle{Blow-up for a Keller--Segel equation}
\shortauthors{J. Hwang}

\title [mode = title]{Fujita type blow-up for a Keller--Segel equation with porous medium diffusion and a time-dependent source}

\author{Jaeho Hwang}[orcid=0000-0002-1867-034X]
\ead{hjaeho@ewha.ac.kr}
\affiliation{organization={Department of Mathematics and Human-Centered Artificial Intelligence Research Institute, Ewha Womans University},
		city={Seoul},
		postcode={03760},
		country={Republic of Korea}}

\begin{abstract}
We study solutions to the Keller--Segel equation $u_t=\Delta u^m-\chi\nabla\cdot(u\nabla v)+h(t)u^p$, $-\Delta v=u$ in $\R^N$ with $m>1$ and $p>1$ which are radially symmetric and nonincreasing in $|x|$. We give a necessary and sufficient condition on $h$ for the finite time blow-up of all these solutions. If $m>2-\frac2N$, then this condition is $\int_0^\infty h(t)\,dt=\infty$ and does not depend on $p$. If $m\le2-\frac2N$, then it is the same as without aggregation. In the first case we also determine the blow-up rate for $1<p<m+\frac2N$. For $1<p<2$ we obtain the exact constant and the blow-up profile, which is a stationary solution of the equation without the source.
\end{abstract}

\begin{highlights}
\item Sources for which all radially nonincreasing solutions blow up are characterized.
\item For $m>2-2/N$, the condition does not depend on the exponent $p$ of the source.
\item For $m\le2-2/N$, the condition is the same as without aggregation.
\item For $m>2-2/N$, the blow-up rate is determined if $1<p<m+2/N$.
\item For $1<p<2$, the exact constant and a stationary blow-up profile are obtained.
\end{highlights}


\maketitle

\section{Introduction}\label{sec:intro}

In this paper, we study the blow-up of solutions to the Keller--Segel equation with porous medium diffusion and a time-dependent source
\begin{equation}\label{P}
\begin{cases}
u_t=\Delta u^m-\chi\nabla\cdot(u\nabla v)+h(t)u^p, & (x,t)\in\R^N\times(0,T),\\
-\Delta v=u, & (x,t)\in\R^N\times(0,T),\\
u(x,0)=u_0(x), & x\in\R^N,
\end{cases}
\end{equation}
where $N\ge1$, $m>1$, $p>1$, $\chi>0$ and $h$ is a nonnegative continuous function on $[0,\infty)$.

For $h\equiv0$, problem \eqref{P} is a model of chemotaxis \cite{HP09,KS70}. Here $u$ is the density of cells, and $v$ is the concentration of a chemical which attracts the cells, is produced by them and diffuses much faster than they do \cite{CS08,JL92}. The same equation describes self-gravitating particles, where $u$ is the mass density, $-v$ is the gravitational potential and the pressure is proportional to $u^m$ \cite{CS08}. For $h\equiv1$ the source is the one in the classical problem of Fujita \cite{F66}, who studied for which $p$ all nontrivial nonnegative solutions to $u_t=\Delta u+u^p$ blow up in finite time.

Each of the two nonlinear terms has its own critical value. For $\chi=0$ and $h\equiv1$, all nontrivial nonnegative solutions blow up in finite time if and only if $p\le m+\frac2N$ (see the survey \cite{DL00}). For $\chi=0$ and $m>1$, the critical exponent was found in \cite{Qi98} for $h(t)=t^s$ with $s\ge0$, and in \cite{LL12} on cones when $h$ behaves like a power of $t$. For $\chi=0$ and $m=1$, necessary and sufficient conditions on the function $h$ were given in \cite{CH25} on cones, which include $\R^N\setminus\{0\}$, and in \cite{CH26} on bounded domains. The corresponding result on $\R^N$ for the fractional Laplacian is in \cite{CH24}. On the other hand, for $h\equiv0$ and $N\ge3$ all solutions exist globally if $m>2-\frac2N$, while some solutions blow up in finite time if $m\le2-\frac2N$ (see \cite{BRB11,BCL09}, and \cite{S06} for the equation $-\Delta v+v=u$). The purpose of this paper is to show how the aggregation changes the condition for the blow-up of all solutions, and how fast the solutions blow up.

Throughout this paper, the initial value $u_0$ is a nontrivial function in $L^1(\R^N)\cap L^\infty(\R^N)$ which is nonnegative, radially symmetric and nonincreasing in $|x|$. Then \eqref{P} has a unique maximal solution on some interval $[0,T_{\max})$ with the same properties (see Proposition \ref{prop:exist}). We say that $u$ \emph{blows up in finite time} if $T_{\max}<\infty$, and in this case $\|u(\cdot,t)\|_\infty\to\infty$ as $t\to T_{\max}$. We put
\begin{equation}\label{alpha}
\alpha:=\frac N{N(m-1)+2}\qquad\text{and}\qquad\gamma:=N(m-2)+2 .
\end{equation}
Note that $\gamma>0$ if and only if $m>2-\frac2N$, and that $\alpha\ge1$ if and only if $m\le2-\frac2N$. Since $m>1$, the second case occurs only for $N\ge3$.

Now, we state the main results. The first two theorems characterize the functions $h$ for which all solutions blow up.

\begin{Theorem}\label{thm:1}
Let $m>2-\frac2N$. Then all solutions to \eqref{P} blow up in finite time if and only if
\[
\int_0^\infty h(t)\,dt=\infty .
\]
\end{Theorem}

\begin{Theorem}\label{thm:2}
Let $m\le2-\frac2N$. Then all solutions to \eqref{P} blow up in finite time if and only if
\[
\int_0^\infty(1+t)^{-\alpha(p-1)}h(t)\,dt=\infty .
\]
\end{Theorem}

Let $h\equiv1$. If $m\le2-\frac2N$, then all solutions blow up if and only if $p\le m+\frac2N$, as in the case $\chi=0$. If $m>2-\frac2N$, then all solutions blow up for every $p>1$. Thus the aggregation changes the Fujita exponent from $m+\frac2N$ to $\infty$ exactly in the range where it does not cause blow-up by itself (see Section \ref{sec:dich} for $N\le2$). The reason is the following. For $m>2-\frac2N$ the equation without the source has compactly supported stationary solutions of arbitrarily small mass. Small solutions do not spread, and the source increases their mass until they blow up. For $m\le2-\frac2N$ small solutions spread as in the case $\chi=0$ and decay like $t^{-\alpha}$, which leads to the weight in Theorem \ref{thm:2}. For self-gravitating particles in $\R^3$, the borderline value $m=\frac43$ is the exponent at which the Chandrasekhar limiting mass of white dwarf stars occurs \cite{CS08}.

The stationary solutions also determine the blow-up rate. Let $m>2-\frac2N$ and let $\phi$ be the solution to the Lane--Emden equation
\begin{equation}\label{LE}
\phi''+\frac{N-1}z\phi'+\frac{\chi(m-1)}m\,\phi^{\frac1{m-1}}=0,\qquad\phi(0)=1,\qquad\phi'(0)=0 .
\end{equation}
It has a first zero $z_*\in(0,\infty)$ (see Section \ref{sec:pre}). We put $f:=\phi^{\frac1{m-1}}$ on $[0,z_*]$, $f:=0$ on $(z_*,\infty)$ and
\begin{equation}\label{cstar}
c_*:=\frac2\gamma\cdot\frac{\int_0^\infty z^{N-1}f^p\,dz}{\int_0^\infty z^{N-1}f\,dz}.
\end{equation}

\begin{Theorem}\label{thm:3}
Let $m>2-\frac2N$ and $1<p<m+\frac2N$. Suppose that $u$ blows up at a finite time $T$ with $h(T)>0$, and put $K(t):=\|u(\cdot,t)\|_\infty$.
\begin{enumerate}[(i)]
\item There are $c_0,c_1>0$ such that
\begin{equation}\label{rate}
c_0(T-t)^{-\frac1{p-1}}\le K(t)\le c_1(T-t)^{-\frac1{p-1}},\qquad 0\le t<T .
\end{equation}
\item If $p<2$, then, as $t\to T$,
\begin{gather*}
(T-t)^{\frac1{p-1}}K(t)\to\big[(p-1)c_*h(T)\big]^{-\frac1{p-1}}\qquad\text{and}\\
K(t)^{-1}u\big(K(t)^{-\frac{2-m}2}x,t\big)\to f(|x|)
\end{gather*}
uniformly in $x\in\R^N$.
\end{enumerate}
\end{Theorem}

For $p<2$ the aggregation is stronger than the source where $u$ is large, and its scaling would suggest the rate $(T-t)^{-1}$. However, the diffusion balances the aggregation, and $u$ stays close to the stationary solutions $u_b(x)=bf(b^{\frac{2-m}2}|x|)$. Only the source changes their mass. This gives the equation $b'=c_*h(t)b^p$ for the height, which explains the rate and the constant in Theorem \ref{thm:3}.

All proofs are based on one tool. The mass function of $u$ satisfies a scalar equation with a comparison principle (Proposition \ref{prop:comp}), and we compare it with explicit functions. These are the stationary solutions for $m>2-\frac2N$ and the Barenblatt solutions for $m\le2-\frac2N$, where one parameter depends on time. The mass function was introduced for chemotaxis models in \cite{JL92}. For $h\equiv0$ and $N\ge3$, Kim and Yao \cite{KY12} proved such a comparison principle and the monotonicity of the solutions in $|x|$. They also compared the solutions with rescaled stationary solutions and rescaled Barenblatt solutions of constant mass, and found the behavior of the solutions as $t\to\infty$. In this paper, the source increases the mass of the comparison functions, and this leads to the conditions on $h$ and to the blow-up rate.

For $\chi=0$ the rate in \eqref{rate} is well known (see \cite[Chapter~IV]{SGKM95}, and \cite{AS10} for radially symmetric solutions with $m<p<m\frac{N+2}{(N-2)_+}$). The usual scaling argument for the upper bound uses that the limit equation has no nontrivial global solutions \cite{FS01}. It does not apply for $p<2$, since the limit equation is then \eqref{P} with $h\equiv0$, which has stationary solutions.

We organize this paper as follows. In Section \ref{sec:pre}, we introduce the mass function, prove the comparison principle and the existence of solutions, and study the stationary solutions. In Section \ref{sec:dich}, we prove Theorems \ref{thm:1} and \ref{thm:2}. Section \ref{sec:rate} is devoted to the proof of Theorem \ref{thm:3}. Section \ref{sec:concl} contains the conclusions. The letters $c_0,c_1,\dots$ denote positive constants, which may be different in different proofs.

\section{Preliminaries}\label{sec:pre}

In this section, we reduce problem \eqref{P} to a scalar equation, prove a comparison principle for this equation and introduce the stationary solutions with which the solutions to \eqref{P} will be compared.

We write $r=|x|$ and identify a radially symmetric function with a function of $r$. The difficulty in \eqref{P} is that $\nabla v$ depends on $u$ in a nonlocal way. For radially symmetric functions, however, this dependence is simple. We put
\begin{equation}\label{U}
U(r,t):=\int_0^rs^{N-1}u(s,t)\,ds
\end{equation}
and call $U$ the \emph{mass function} of $u$, since $U(r,t)$ is the mass of $u(\cdot,t)$ in the ball $\{|x|<r\}$ up to a constant factor. If $v$ is radially symmetric, then an integration of $-\Delta v=u$ over this ball gives
\begin{equation}\label{gradv}
\nabla v(x,t)=-U(r,t)r^{-N}x ,
\end{equation}
and from now on $\nabla v$ in \eqref{P} is given by this formula. A nonnegative function $u$ which is radially symmetric and nonincreasing in $r$ is called a \emph{solution} to \eqref{P} on $[0,T)$ if
\[
u\in L^\infty\big(0,T';L^1(\R^N)\cap L^\infty(\R^N)\big)\qquad\text{and}\qquad\nabla u^m\in L^2\big(\R^N\times(0,T')\big)
\]
for all $T'<T$, and if the first equation in \eqref{P} holds in the sense of distributions with the initial value $u_0$.

Next, we integrate the first equation in \eqref{P} over the ball $\{|x|<r\}$. Then we see that $U$ is continuous on $[0,\infty)\times[0,T)$, after a modification of $u$ on a null set of times, and that
\begin{equation}\label{mass}
U_t=r^{N-1}(u^m)_r+\chi uU+h(t)\int_0^rs^{N-1}u^p\,ds
\end{equation}
almost everywhere. Since $U_r=r^{N-1}u$, this is an equation for $U$ alone. The aggregation has become a local term, and only the source is nonlocal. Moreover, estimates for $U$ lead to estimates for $u$. In fact, since $u$ is nonincreasing in $r$, so is $r^{-N}U$, and we have for all $r,R>0$
\begin{equation}\label{mono}
\begin{gathered}
\|u(\cdot,t)\|_\infty=\lim_{s\to0}\frac{N\,U(s,t)}{s^N},\qquad u(r,t)\le\frac{N\,U(r,t)}{r^N},\\
U(r,t)\ge U(R,t)\min\Big\{\frac rR,1\Big\}^N .
\end{gathered}
\end{equation}

In general, the order of two solutions to \eqref{P} is not preserved in time, since a larger mass near the origin attracts the mass outside more strongly. However, the order of their mass functions is preserved, and this is the main tool of this paper. Since we want to compare solutions with explicit functions, we state this result for functions which satisfy \eqref{mass} only with an inequality, and we also allow domains with a moving boundary. Let $t_0<t_1$, let $\rho$ be either identically $\infty$ or a positive Lipschitz continuous function on $[t_0,t_1]$, and put $\mathcal Q:=\{(r,t):0<r<\rho(t),\ t_0<t<t_1\}$. A bounded function $w\ge0$ on $\mathcal Q$ is called a \emph{subsolution} if its mass function $W(r,t):=\int_0^rs^{N-1}w(s,t)\,ds$ satisfies
\begin{equation}\label{sub}
W_t\le r^{N-1}(w^m)_r+\chi wW+h(t)\int_0^rs^{N-1}w^p\,ds
\end{equation}
almost everywhere in $\mathcal Q$, and a \emph{supersolution} if the reversed inequality holds. Here we always assume that $W$ is continuous on $\overline{\mathcal Q}$ and that $W_t$ and $r^{N-1}(w^m)_r$ are square integrable on $\mathcal Q$ with the weight $r^{1-N}e^{-r}$. This holds for solutions by \eqref{mass}, and it is easily seen for all explicit functions below.

\begin{Prop}\label{prop:comp}
Let $w_1$ be a subsolution which is nonincreasing in $r$ and has a bounded mass function $W_1$, and let $w_2$ be a supersolution with the mass function $W_2$. If $W_1\le W_2$ for $t=t_0$ and, in the case $\rho\not\equiv\infty$, also for $r=\rho(t)$, then $W_1\le W_2$ in $\mathcal Q$.
\end{Prop}

\begin{proof}
The idea is to estimate the positive part of $D:=W_1-W_2$ in a weighted $L^q$ space and to let $q\to\infty$ at the end. Let $L$ be a common bound of $w_1$ and $w_2$, and extend $D_+$ by zero to $r\ge\rho(t)$. Since $W_1$ is bounded, there is $c_0>0$ with
\begin{equation}\label{onD}
0\le W_2<W_1\le c_0\min\{r^N,1\}\qquad\text{on }\{D>0\}.
\end{equation}
We write $d\varrho:=r^{1-N}e^{-r}dr$ and $Y_q(t):=\int_0^\infty D_+^q\,d\varrho$ for $q\ge2$. Since $D_+$ vanishes at $r=\rho(t)$, the function $Y_q$ is absolutely continuous with $Y_q'=q\int_0^\infty D_+^{q-1}D_t\,d\varrho$. On the other hand, we have
\[
D_t\le r^{N-1}(w_1^m-w_2^m)_r+\chi(w_1W_1-w_2W_2)+h(t)\int_0^rs^{N-1}(w_1^p-w_2^p)\,ds .
\]
Hence $Y_q'\le I_1+I_2+I_3$, where $I_1$, $I_2$ and $I_3$ are the contributions of the diffusion, the aggregation and the source. We estimate them one after the other, and the constants $c_1$ and $c_2$ below do not depend on $q$.

For the diffusion, we use that $D_r=r^{N-1}(w_1-w_2)$. An integration by parts, where no boundary terms occur by \eqref{onD}, gives
\begin{align*}
I_1&=-q(q-1)\int_0^\infty r^{N-1}(w_1^m-w_2^m)(w_1-w_2)D_+^{q-2}e^{-r}dr\\
&\quad+q\int_0^\infty(w_1^m-w_2^m)D_+^{q-1}e^{-r}dr\le c_1Y_q ,
\end{align*}
where the last step follows from $|w_1^m-w_2^m|\le mL^{m-1}|w_1-w_2|$ and Young's inequality. For the aggregation, we write $w_1W_1-w_2W_2=w_1D+W_2r^{1-N}D_r$ and integrate by parts again. This yields
\[
I_2\le q\chi LY_q-\chi\int_0^\infty D_+^q\big(W_2r^{2-2N}e^{-r}\big)_rdr\le(q\chi L+c_2)Y_q ,
\]
since $W_2r^{-N}$ and $W_2r^{1-N}$ are bounded on $\{D>0\}$ by \eqref{onD}.

The source term is nonlocal, and here we need the monotonicity of $w_1$. By the convexity of $s\mapsto s^p$, we have $w_1^p-w_2^p\le pw_1^{p-1}(w_1-w_2)$. Since $s^{N-1}(w_1-w_2)=D_s$ and $w_1^{p-1}$ is nonincreasing in $s$, it follows that
\begin{align*}
\int_0^rs^{N-1}(w_1^p-w_2^p)\,ds&\le pw_1^{p-1}(r,t)D(r,t)+p\int_0^rD\,d\big(-w_1^{p-1}\big)\\
&\le2pL^{p-1}D^*(r,t),
\end{align*}
where $D^*(r,t):=\sup_{0<s\le r}D_+(s,t)$. By H\"older's inequality,
\[
I_3\le2pqL^{p-1}h\,Y_q^{1-\frac1q}\|D^*(\cdot,t)\|_{L^q(\varrho)} .
\]

Now, we divide the inequality for $Y_q'$ by $qY_q^{1-\frac1q}$, integrate over $(t_0,t)$ and let $q\to\infty$. By \eqref{onD}, $D^*(\cdot,t)$ is bounded in $L^2(\varrho)$. Hence the norms of $D_+(\cdot,t)$ and $D^*(\cdot,t)$ in $L^q(\varrho)$ converge to $A(t):=\sup_rD_+(r,t)$, and we obtain
\[
A(t)\le\int_{t_0}^t\big(\chi L+2pL^{p-1}h(s)\big)A(s)\,ds .
\]
Gronwall's inequality gives $A\equiv0$, which means that $W_1\le W_2$.
\end{proof}

The comparison principle shows at once that a solution is determined by its initial value. The existence follows from a standard approximation, and we obtain the following result, which we have already used in Section \ref{sec:intro}.

\begin{Prop}\label{prop:exist}
There are $T_{\max}\in(0,\infty]$ and a unique maximal solution $u$ to \eqref{P} on $[0,T_{\max})$. If $T_{\max}<\infty$, then $\|u(\cdot,t)\|_\infty\to\infty$ as $t\to T_{\max}$.
\end{Prop}

\begin{proof}
If two solutions have the same initial value, then Proposition \ref{prop:comp} can be applied in both directions. Hence they coincide as long as both exist, and it remains to show the existence. For this purpose, we consider \eqref{P} on the balls $B_k:=\{|x|<k\}$, $k\ge3$, with the small positive boundary value $\eps_k:=k^{-N-1}$. Let $h_k$ be smooth nonnegative functions with $h_k\to h$ locally uniformly on $[0,\infty)$, and let $a_k:=\eps_k+j_k*(u_0\mathbf 1_{B_{k/2}})$, where $j_k$ is a radially nonincreasing mollifier supported in $B_{1/k}$. By \eqref{gradv}, the first equation in \eqref{P} with $h_k$ in place of $h$ is
\begin{equation}\label{Pk}
u_t=\Delta u^m+\chi r^{1-N}Uu_r+\chi u^2+h_k(t)u^p .
\end{equation}
The constant $\eps_k$ is a subsolution to this equation. Therefore, \eqref{Pk} is uniformly parabolic as long as $u$ is bounded, and the nonlocal function $U$ occurs only in a lower order term. By the linear theory \cite{LSU,Li} and Schauder's fixed point theorem, there is a radially symmetric classical solution $u_k$ to \eqref{Pk} in $B_k$ with $u_k=\eps_k$ on $\partial B_k$ and $u_k(\cdot,0)=a_k$, which exists as long as it is bounded. Its derivative $(u_k)_r$ satisfies a linear parabolic equation, vanishes at $r=0$ and is nonpositive at $r=k$ and at $t=0$. By the maximum principle, $u_k$ is nonincreasing in $r$.

We need bounds for $u_k$ which do not depend on $k$. Let $L\ge\|u_0\|_\infty+1$ and $h^*\ge\max_{[0,1]}h+1$. Since $u_k(\cdot,t)$ attains its maximum at the origin, the function $z(t):=u_k(0,t)$ satisfies $z'\le\chi z^2+h_kz^p$. Hence there is $\tau>0$, depending only on $L$, $h^*$, $\chi$ and $p$, such that $u_k\le2L$ on $[0,\tau]$ for all large $k$. If we integrate \eqref{Pk} over $B_k$ and use that $(u_k)_r\le0$ at $r=k$, then we see that the mass of $u_k$ is bounded on $[0,\tau]$, uniformly in $k$. If we multiply \eqref{Pk} by $u_k^m-\eps_k^m$ and integrate, then we obtain a uniform bound for $\nabla u_k^m$ in $L^2(B_k\times(0,\tau))$.

With these bounds we can let $k\to\infty$. The mass function $U_k$ of $u_k$ satisfies \eqref{mass} for $r<k$ with $h_k$ in place of $h$. Therefore, $(U_k)_r$ is bounded and $(U_k)_t$ is bounded in $L^2$ on $(0,R)\times(0,\tau)$ for every $R>0$. Hence the functions $U_k$ are equicontinuous there, and a subsequence converges locally uniformly to a function $U$. As functions of $r^N$ the functions $U_k(\cdot,t)$ are concave. This implies that their derivatives converge wherever $U(\cdot,t)$ is differentiable, and we obtain $u_k\to u:=r^{1-N}U_r$ almost everywhere. Thus we can pass to the limit in the weak formulation of \eqref{Pk}, and $u$ is a solution to \eqref{P} on $[0,\tau]$.

Since $\tau$ depends only on the bounds $L$ and $h^*$, a solution on $[0,T)$ with $T<\infty$ can be extended beyond $T$ if $\|u(\cdot,t_j)\|_\infty$ is bounded for a sequence $t_j\to T$. This gives the maximal solution and the last assertion.
\end{proof}

We now look for explicit functions with which the solutions can be compared. The simplest ones are the stationary solutions to the equation without the source. By \eqref{mass}, a function $w=w(r)$ with the mass function $W$ is such a solution if
\begin{equation}\label{station}
r^{N-1}(w^m)_r+\chi wW=0 .
\end{equation}
Where $w$ is positive, we can divide by $w$ and obtain $r^{N-1}(w^{m-1})_r=-\frac{\chi(m-1)}mW$. A differentiation of this equation shows that $\phi:=w^{m-1}$ is a solution to the Lane--Emden equation \eqref{LE} if $w(0)=1$.

Let $m>2-\frac2N$ and let $\phi$ be the solution to \eqref{LE}. First, we show that $\phi$ has a zero, as we have claimed in Section \ref{sec:intro}. Suppose on the contrary that $\phi>0$ on $[0,\infty)$, and put $n:=\frac1{m-1}$. Integrating \eqref{LE}, we have
\begin{equation}\label{LEint}
-z^{N-1}\phi'(z)=\frac{\chi(m-1)}m\int_0^zs^{N-1}\phi^n\,ds .
\end{equation}
Hence $\phi$ is decreasing, $-\phi'\ge c_0z\phi^n$ for $z>0$, and $-\phi'\ge c_1z^{1-N}$ for $z\ge1$. The last inequality is impossible if $N\le2$, and it gives $\phi\ge c_2z^{2-N}$ for $z\ge1$ if $N\ge3$. On the other hand, if $n\le1$, then $-\phi'\ge c_0z\phi^n$ implies that $\phi$ vanishes at a finite point or decays faster than every power of $z$. If $n>1$, then it implies $\phi\le c_3z^{-\frac2{n-1}}$, and therefore $N-2\ge\frac2{n-1}$, which means $m\le2-\frac2N$. This is a contradiction in all cases.

Therefore, $\phi$ has a first zero $z_*$, and the function $f$ defined in Section \ref{sec:intro} is continuous and vanishes for $z\ge z_*$. We put
\begin{gather*}
F(z):=\int_0^zs^{N-1}f\,ds,\qquad Q(z):=\int_0^zs^{N-1}f^p\,ds,\\
F_\infty:=F(z_*),\qquad Q_\infty:=Q(z_*),
\end{gather*}
so that $c_*=\frac{2Q_\infty}{\gamma F_\infty}$. By \eqref{LEint}, the function $f$ satisfies \eqref{station}, that is
\begin{equation}\label{stat}
z^{N-1}(f^m)'=-\chi fF .
\end{equation}
Moreover, since $f$ is nonincreasing with $f(0)=1$, we have $z^Nf\le NF$ and
\begin{equation}\label{FQ}
\frac{Q_\infty}{F_\infty}F\le Q\le F,\qquad F_\infty\min\Big\{\frac z{z_*},1\Big\}^N\le F(z)\le\min\Big\{\frac{z^N}N,F_\infty\Big\}.
\end{equation}

Equation \eqref{station} is invariant under scaling, and thus we obtain from $f$ a stationary solution for every height $b>0$. In fact, if we put
\begin{equation}\label{ub}
u_b(r):=bf(z),\quad U_b(r):=\int_0^rs^{N-1}u_b\,ds=b^{\frac\gamma2}F(z),\quad z:=b^{\frac{2-m}2}r ,
\end{equation}
then \eqref{stat} gives $r^{N-1}(u_b^m)_r+\chi u_bU_b=0$. The mass of $u_b$ is proportional to $b^{\frac\gamma2}$ and tends to zero as $b\to0$, since $\gamma>0$. As we will see in the next section, this means that every solution to \eqref{P}, no matter how small it is, can be compared with some $u_b$ from below. This is the crucial difference from the case $m\le2-\frac2N$.

\section{Proofs of Theorems \ref{thm:1} and \ref{thm:2}}\label{sec:dich}

In this section, we prove the two theorems on the blow-up of all solutions. The idea is the same in both cases. We take explicit solutions to the equation without the source and let one parameter depend on time in such a way that the source is taken into account. Thus the blow-up of solutions to \eqref{P} is reduced to the blow-up of solutions to an ordinary differential equation for this parameter.

We begin with the case $m>2-\frac2N$ and use the stationary solutions $u_b$. Let $b=b(t)$ be a positive $C^1$ function, and let $w(r,t):=u_{b(t)}(r)$ with the mass function $W=U_{b(t)}$. Since $u_b$ is stationary, the first two terms on the right-hand side of \eqref{sub} cancel, and we have only to compare $W_t$ with the source. With $z$ as in \eqref{ub}, a direct calculation gives
\begin{equation}\label{Wt}
\begin{gathered}
W_t=b'b^{\frac\gamma2-1}H(z),\qquad H:=\tfrac12\big(\gamma F+(2-m)z^Nf\big),\\
\int_0^rs^{N-1}w^p\,ds=b^{p+\frac\gamma2-1}Q(z).
\end{gathered}
\end{equation}
Since $0\le z^Nf\le NF$ and $\gamma+N(2-m)=2$, the function $H$ lies between $\min\{1,\frac\gamma2\}F$ and $\max\{1,\frac\gamma2\}F$. Hence we see from \eqref{FQ} that $w$ is a subsolution if $b'=c_0h(t)b^p$ with $c_0:=\frac{Q_\infty}{F_\infty\max\{1,\gamma/2\}}$, and that it is a supersolution if $b'=c_1h(t)b^p$ with $c_1:=\max\{1,\frac2\gamma\}$. If $\int_0^\infty h\,dt=\infty$, then all positive solutions to these equations blow up in finite time. If the integral is finite, then the solutions with a small initial value are bounded. Now, we transfer this dichotomy to \eqref{P} by the comparison principle.

\begin{proof}[Proof of Theorem \ref{thm:1}]
First, let $\int_0^\infty h\,dt=\infty$, and let $u$ be a solution. Since $u_0$ is nontrivial and nonincreasing in $r$, we have $U(r,0)\ge c_2\min\{r,1\}^N$. On the other hand, we see from \eqref{FQ} and \eqref{ub} that $U_b(r)\le\min\{\frac{br^N}N,b^{\frac\gamma2}F_\infty\}$. Hence $U_{b(0)}\le U(\cdot,0)$ if $b(0)$ is small enough. The solution to $b'=c_0h(t)b^p$ blows up at a finite time $T_0$, and Proposition \ref{prop:comp} gives $U\ge U_{b(t)}$ for $t<\min\{T_0,T_{\max}\}$. If $T_{\max}>T_0$, then $\lim_{r\to\infty}U(r,t)\ge b(t)^{\frac\gamma2}F_\infty\to\infty$ as $t\to T_0$, which is impossible since $u(\cdot,t)$ is bounded in $L^1(\R^N)$ for $t\le T_0$. Therefore $T_{\max}\le T_0$.

Now let $\int_0^\infty h\,dt<\infty$. We choose $b(0)$ so small that the solution to $b'=c_1h(t)b^p$ satisfies $b\le2^{\frac1{p-1}}b(0)$ on $[0,\infty)$. Since $U_{b(0)}(r)\ge c_3\min\{r,1\}^N$, we have $U(\cdot,0)\le U_{b(0)}$ if $\|u_0\|_1+\|u_0\|_\infty$ is small enough. Proposition \ref{prop:comp} gives $U\le U_{b(t)}$, and \eqref{mono} yields
\[
\|u(\cdot,t)\|_\infty\le\lim_{r\to0}\frac{N\,U_{b(t)}(r)}{r^N}=b(t)\le2^{\frac1{p-1}}b(0),\qquad 0\le t<T_{\max}.
\]
Hence $T_{\max}=\infty$ by Proposition \ref{prop:exist}.
\end{proof}

If $h\equiv0$, then the same argument with a large constant $b$ shows that all solutions are global for $m>2-\frac2N$ and every $N\ge1$. In fact, since $\gamma+N(2-m)=2$, we see from \eqref{FQ} and \eqref{ub} that $U_b(r)\ge F_\infty\min\{z_*^{-N}br^N,b^{\frac\gamma2}\}$, and hence $U(\cdot,0)\le U_b$ if $b$ is large enough.

Next, we turn to the case $m\le2-\frac2N$. Here $\gamma\le0$, and stationary solutions with a small height do not have a small mass. Therefore, they cannot be used for small solutions, which spread as in the case $\chi=0$. Instead, we use the Barenblatt solutions to $u_t=\Delta u^m$ \cite{V07}, whose amplitude takes the role of $b$. We put $\beta:=\frac\alpha N$, $\nu:=1+\frac{N(m-1)}2$, $\kappa_0:=\frac{\beta(m-1)}{2m}$ and $\tau:=1+t$. For $\kappa>0$ let
\[
g(y):=\big(1-\kappa y^2\big)_+^{\frac1{m-1}},\qquad G(y):=\int_0^ys^{N-1}g\,ds,\qquad Q_1(y):=\int_0^ys^{N-1}g^p\,ds ,
\]
and for a positive $C^1$ function $\lambda=\lambda(t)$ let
\[
w(r,t):=\lambda\tau^{-\alpha}g(y),\qquad y=\lambda^{-\frac{m-1}2}\tau^{-\beta}r .
\]
If $\lambda$ is constant and $\kappa=\kappa_0$, then $w$ is a Barenblatt solution. In general, a direct calculation gives $W=\lambda^\nu G(y)$, $\int_0^rs^{N-1}w^p\,ds=\lambda^{p+\nu-1}\tau^{-\alpha(p-1)}Q_1(y)$ and
\begin{equation}\label{bar}
\begin{gathered}
W_t-r^{N-1}(w^m)_r=\lambda^{\nu-1}\lambda'H_1(y)+\beta\Big(\frac\kappa{\kappa_0}-1\Big)\lambda^\nu\tau^{-1}y^Ng(y),\\
H_1:=\nu G-\frac{m-1}2y^Ng .
\end{gathered}
\end{equation}
The second term on the right-hand side of \eqref{bar} vanishes for $\kappa=\kappa_0$. For $\kappa>\kappa_0$ it is positive, and we will use it to control the aggregation. As in \eqref{FQ}, we have $y^Ng\le NG$ and
\begin{equation}\label{GQ}
G\le H_1\le\nu G,\qquad\frac{Q_1(\infty)}{G(\infty)}G\le Q_1\le G,\qquad G(y)\le\frac{y^N}N .
\end{equation}

\begin{proof}[Proof of Theorem \ref{thm:2}]
First, let $\int_0^\infty\tau^{-\alpha(p-1)}h\,dt=\infty$. Since the aggregation only supports the blow-up, we can neglect it. We take $\kappa=\kappa_0$ and $\lambda'=c_0\tau^{-\alpha(p-1)}h(t)\lambda^p$ with $c_0:=\frac{Q_1(\infty)}{\nu G(\infty)}$. By \eqref{bar}, \eqref{GQ} and $\chi wW\ge0$, $w$ is a subsolution. Moreover, $\lambda$ blows up in finite time, and $W(r,0)\le\min\{\frac{\lambda(0)r^N}N,\lambda(0)^\nu G(\infty)\}$. The rest of the proof is the same as for Theorem \ref{thm:1}.

Now let $\int_0^\infty\tau^{-\alpha(p-1)}h\,dt<\infty$. In this case, the aggregation has to be controlled, and this is possible since $\alpha\ge1$. We take $\kappa=2\kappa_0$ and $\lambda'=\tau^{-\alpha(p-1)}h(t)\lambda^p$ with $\lambda(0)$ so small that $\lambda\le\frac\alpha\chi$ on $[0,\infty)$. Then \eqref{GQ} gives
\[
\chi wW=\chi\lambda^{\nu+1}\tau^{-\alpha}gG\le\frac{\chi\lambda}N\lambda^\nu\tau^{-1}y^Ng\le\beta\lambda^\nu\tau^{-1}y^Ng ,
\]
and the right-hand side is the second term in \eqref{bar}. Together with $H_1\ge G\ge Q_1$, this shows that $w$ is a supersolution. As in the proof of Theorem \ref{thm:1}, we conclude that $u$ is global and $\|u(\cdot,t)\|_\infty\le\lambda(t)(1+t)^{-\alpha}$ if $\|u_0\|_1+\|u_0\|_\infty$ is small enough.
\end{proof}

In this proof, the assumption $m\le2-\frac2N$ was used only to control the aggregation. Hence for $\chi=0$ the condition in Theorem \ref{thm:2} is necessary and sufficient for every $m>1$. For $h(t)=t^s$ with $s\ge0$ it gives the critical exponent $m+s(m-1)+\frac{2+2s}N$ of \cite{Qi98}. We also note that the blow-up parts of both theorems hold for radially symmetric weak solutions which are not monotone in $r$. In fact, the monotonicity of $w_1$ in Proposition \ref{prop:comp} is used only for the source term. Hence $U$ is still bounded from below by the mass function of the solution to $u_t=\Delta u^m$ with the same initial value, whose support reaches the origin in finite time \cite{KY12,V07}. This gives $U(r,t_0)\ge c_0\min\{r,1\}^N$ for some $t_0$, and from this time on the proofs apply without change.

\section{Proof of Theorem \ref{thm:3}}\label{sec:rate}

In this section, we prove Theorem \ref{thm:3}. Let its assumptions be satisfied, and put
\begin{gather*}
M(t):=\lim_{r\to\infty}U(r,t),\qquad\bar h:=\max_{[0,T]}h,\\
\bar p:=\max\{p,2\},\qquad\bar\gamma:=2-N(\bar p-m).
\end{gather*}
The numbers $\bar p$ and $\bar\gamma$ have the following meaning. If we expand the aggregation term in \eqref{P}, we obtain the reaction term $\chi u^2$. Hence $\bar p$ is the exponent of the stronger reaction for large $u$. The diffusion balances this reaction at the height $B$ if the length is of order $B^{\frac{m-\bar p}2}$, and the mass which belongs to this height and this length is of order $B^{\frac{\bar\gamma}2}$. The assumptions on $m$ and $p$ mean that $\bar\gamma>0$, so that a large height requires a large mass. Since $h(T)>0$, we can fix $h_0>0$ and $t_0<T$ such that $h\ge h_0$ on $[t_0,T]$. Moreover, letting $r\to\infty$ in \eqref{mass}, we see that $M$ is nondecreasing and
\begin{equation}\label{Mprime}
M'(t)=h(t)\int_0^\infty r^{N-1}u^p\,dr\qquad\text{for almost all }t\in(0,T).
\end{equation}

We begin with the upper bound in \eqref{rate}. Suppose that the maximum of $u$ reaches a large value $B$ at some time. We will see that shortly before this time a mass of order $B^{\frac{\bar\gamma}2}$ was concentrated near the origin on the length $B^{\frac{m-\bar p}2}$, and that such a concentration leads to blow-up within a time of order $B^{1-p}$. We prove the second statement first.

\begin{Lemma}\label{lem:up}
For every $a>0$ there is $c_0=c_0(a)>0$ with the following property. If $t\in[t_0,T)$, $B>0$ and
\begin{equation}\label{conc}
U(r,t)\ge aB\min\big\{r,B^{\frac{m-\bar p}2}\big\}^N\qquad\text{for all }r>0,
\end{equation}
then $T-t\le c_0B^{1-p}$.
\end{Lemma}

\begin{proof}
As in the proof of Theorem \ref{thm:1}, we use a subsolution with the profile $f$ and a height which grows by the source. Let $c_1:=1$ if $p\le2$, and let $c_1\in(0,1]$ be such that $\chi c_1^2F_\infty\le\frac12h_0Q_\infty$ if $p>2$. For a positive $C^1$ function $b=b(s)$ we put $w(r,s):=bf(z)$ with $z=c_1b^{\frac{\bar p-m}2}r$. By \eqref{stat},
\begin{gather*}
W=c_1^{-N}b^{\frac{\bar\gamma}2}F(z),\qquad W_s=c_1^{-N}b'b^{\frac{\bar\gamma}2-1}\cdot\tfrac12\big(\bar\gamma F+(\bar p-m)z^Nf\big)(z),\\
r^{N-1}(w^m)_r=-\chi c_1^{2-N}b^{\bar p+\frac{\bar\gamma}2-1}(fF)(z),\qquad\int_0^r\zeta^{N-1}w^p\,d\zeta=c_1^{-N}b^{p+\frac{\bar\gamma}2-1}Q(z).
\end{gather*}
If $p\le2$, then $w=u_b$, and the first two terms on the right-hand side of \eqref{sub} cancel. If $p>2$, then the diffusion is controlled by the source, since \eqref{FQ} and the choice of $c_1$ show that the first term in \eqref{sub} is at least $-\frac12h_0\int_0^r\zeta^{N-1}w^p\,d\zeta$. As for the function $H$ in \eqref{Wt}, we have $\frac12(\bar\gamma F+(\bar p-m)z^Nf)\le\max\{1,\frac{\bar\gamma}2\}F$. Hence $w$ is a subsolution for $s\in[t_0,T)$ if $b'=c_2b^p$ with $c_2:=\frac{h_0Q_\infty}{2F_\infty\max\{1,\bar\gamma/2\}}$.

It remains to choose the initial height. The right-hand side of \eqref{conc} is equal to $\min\{aBr^N,aB^{\frac{\bar\gamma}2}\}$, while $W\le\min\{\frac{br^N}N,c_1^{-N}b^{\frac{\bar\gamma}2}F_\infty\}$. Hence there is $c_3=c_3(a)>0$ such that $W(\cdot,t)\le U(\cdot,t)$ if $b(t)=c_3B$. As in the proof of Theorem \ref{thm:1}, $b$ cannot blow up before $T$. This means that $(p-1)c_2(T-t)\le(c_3B)^{1-p}$.
\end{proof}

Now, we show that a large maximum is always preceded by such a concentration of mass, and we complete the proof of the upper bound.

\begin{proof}[Proof of the upper bound in \eqref{rate}]
For $t<T$ we choose $t'\in[0,t]$ with $B:=K(t')\ge\frac12\sup_{[0,t]}K$, and put $t_1:=t'-B^{1-\bar p}$. Then $K\le2B$ on $[0,t]$. As $t\to T$, we have $B\to\infty$ and $t_1\to T$. We claim that there is $a_0>0$, which does not depend on $t$, such that for all $t$ close to $T$
\begin{equation}\label{near}
U(r,s)\ge a_0B\min\big\{r,B^{\frac{m-\bar p}2}\big\}^N\quad\text{for all }r>0\text{ and some }s\in[t_1,t'].
\end{equation}
Then Lemma \ref{lem:up} gives $T-t\le T-s\le c_0B^{1-p}\le2^{p-1}c_0K(t)^{1-p}$, which is the upper bound. Moreover, $M(t)\ge M(s)\ge a_0B^{\frac{\bar\gamma}2}$, and therefore
\begin{equation}\label{KM}
K(t)\le c_1M(t)^{\frac2{\bar\gamma}}\quad\text{for }t\text{ close to }T,\qquad M(t)\to\infty\quad\text{as }t\to T .
\end{equation}

To prove the claim, let $R:=c_2B^{\frac{m-\bar p}2}$ with a small constant $c_2\in(0,1]$. If $U(R,s)\ge\frac{BR^N}{4N}$ for some $s\in[t_1,t']$, then \eqref{near} follows from \eqref{mono}. Suppose on the contrary that $U(R,s)<\frac{BR^N}{4N}$ for all $s\in[t_1,t']$. We show that then the diffusion reduces the maximum of $u$ too much. Let $b(s)$ decrease linearly from $4B$ at $s=t_1$ to $\frac12B$ at $s=t'$, and put
\[
w(r,s):=b(s)\Big(1-\frac{r^2}{2R^2}\Big)^{\frac1m},\qquad 0<r<R .
\]
Then $\frac12b\le w\le b$ and $b'=-\frac72B^{\bar p}$. Hence $W(r,t_1)\ge\frac{2Br^N}N\ge U(r,t_1)$, $W(R,s)\ge\frac{BR^N}{4N}>U(R,s)$ and, if $B\ge1$,
\begin{gather*}
W_s\ge-\frac72B^{\bar p}\,\frac{r^N}N,\qquad r^{N-1}(w^m)_r=-b^mR^{-2}r^N\le-2^{-m}c_2^{-2}B^{\bar p}r^N,\\
\chi wW+h\int_0^r\zeta^{N-1}w^p\,d\zeta\le\big(16\chi+4^p\bar h\big)B^{\bar p}\,\frac{r^N}N .
\end{gather*}
If $c_2$ is small enough, then $w$ is a supersolution, and Proposition \ref{prop:comp} gives $U\le W$ for $r<R$ and $t_1\le s\le t'$. By \eqref{mono}, $B=K(t')\le b(t')=\frac12B$, which is a contradiction.
\end{proof}

Next, we consider the lower bound in \eqref{rate}. If the constant $b>0$ is small, then $U_b\le U(\cdot,0)$. Since $u_b$ is a subsolution, it follows that $K\ge b$ on $[0,T)$. Therefore, it is enough to consider $t$ close to $T$. For $p\ge2$, the lower bound follows from the comparison with a function which does not depend on $r$.

\begin{proof}[Proof of the lower bound in \eqref{rate} for $p\ge2$]
Let $B(s)$ be the solution to $B'=(\chi+\bar h)B^p$ with $B(t)=\max\{K(t),1\}$. Since $p\ge2$ and $B\ge1$, the function $w(r,s):=B(s)$ is a supersolution. By Proposition \ref{prop:comp}, $K\le B$ as long as both functions exist, and hence $B$ blows up not later than $T$. This means that $T-t\ge\frac{B(t)^{1-p}}{(p-1)(\chi+\bar h)}$, which gives the lower bound.
\end{proof}

For $p<2$, the same comparison gives only $K(t)\ge c_0(T-t)^{-1}$, which is weaker than \eqref{rate}. The reason is that a function which does not depend on $r$ ignores the diffusion, although the diffusion balances the aggregation. In fact, we will show that $u(\cdot,t)$ is close to a stationary solution for $t$ close to $T$ and that only the source changes its height. This is the second part of Theorem \ref{thm:3}. Together with $K\ge b$, it implies the lower bound in \eqref{rate} for $p<2$, and thus only this part remains to be proved. We proceed as follows. First, we show that a mass in a ball contracts to the stationary solution with the same mass. Then we show that almost the whole mass of $u(\cdot,t)$ lies in such a ball. Both together imply that $u(\cdot,t)$ is close to the stationary solution with the mass $M(t)$, and we obtain the constant from an ordinary differential equation for $M$.

From now on, let $p<2$, so that $\bar p=2$ and $\bar\gamma=\gamma$. We put
\[
\sigma(t):=T-t,\qquad\vartheta:=\frac\gamma{2(p-1)}>\frac\gamma2,\qquad\Phi:=\frac F{F_\infty}.
\]
A stationary solution is determined by its mass. For $M_1>0$ let
\begin{equation}\label{star}
b_*(M_1):=\Big(\frac{M_1}{F_\infty}\Big)^{\frac2\gamma}\qquad\text{and}\qquad\ell_*(M_1):=b_*(M_1)^{\frac{m-2}2}.
\end{equation}
Then $M_1=F_\infty b_*(M_1)\ell_*(M_1)^N$, and $M_1\Phi(r/\ell_*(M_1))$ is the mass function of the stationary solution $u_b$ with $b=b_*(M_1)$. The following lemma says that a mass $M_1$ in a ball contracts to this stationary solution. Its proof uses the functions with which Kim and Yao \cite{KY12} showed the convergence to the stationary solutions for $h\equiv0$ and $N\ge3$.

\begin{Lemma}\label{lem:contract}
For every $\eps\in(0,1]$ there is $c_0=c_0(\eps)>0$ with the following property. If $U(R,t_1)\ge M_1$ for some $R,M_1>0$ and $t_1\in[0,T)$, then
\[
U(r,t)\ge M_1\Phi\Big(\frac r{(1+\eps)\ell_*(M_1)}\Big),\qquad r>0,\quad t_1+c_0\Big(\frac{R^N}{M_1}+\frac1{b_*(M_1)}\Big)\le t<T .
\]
\end{Lemma}

\begin{proof}
We look for a subsolution which has the profile of a stationary solution and a length which decreases in time. Let $\ell=\ell(t)$ be a positive $C^1$ function, and put $W(r,t):=M_1\Phi(\xi)$ with $\xi=\frac r\ell$. This is the mass function of $w=bf(\xi)$ with $b:=\frac{M_1}{F_\infty\ell^N}$. By \eqref{stat} and \eqref{star}, we have with $\ell_*:=\ell_*(M_1)$
\begin{equation}\label{family}
W_t-r^{N-1}(w^m)_r-\chi wW=-b\ell^Nf(\xi)\Big[\frac{\ell'}\ell\,\xi^N+\chi b\Big(1-\Big(\frac{\ell_*}\ell\Big)^\gamma\Big)F(\xi)\Big].
\end{equation}
Let $\ell$ be the solution to
\[
\frac{\ell'}\ell=-\chi F_\infty z_*^{-N}b\Big(1-\Big(\frac{\ell_*}\ell\Big)^\gamma\Big),\qquad\ell(t_1)^N=\max\Big\{\frac{R^N}{NF_\infty},\ell_*^N\Big\}.
\]
Then $\ell$ is nonincreasing and $\ell\ge\ell_*$. Since $F(\xi)\ge F_\infty z_*^{-N}\xi^N$ on $[0,z_*]$ by \eqref{FQ}, the bracket in \eqref{family} is nonnegative there, and $w$ is a subsolution. By \eqref{mono} and \eqref{FQ}, we have $U(r,t_1)\ge M_1\min\{\frac rR,1\}^N$, and the right-hand side is at least $W(r,t_1)$. Proposition \ref{prop:comp} gives $U\ge W$ for $t\ge t_1$.

It remains to estimate the time in which $\ell$ decreases to $(1+\eps)\ell_*$. As long as $\ell\ge(1+\eps)\ell_*$, we have
\[
(\ell^N)'=-N\chi z_*^{-N}M_1\Big(1-\Big(\frac{\ell_*}\ell\Big)^\gamma\Big)\le-c_1M_1
\]
with $c_1=c_1(\eps)>0$. Hence $\ell\le(1+\eps)\ell_*$ for $t\ge t_1+\frac{\ell(t_1)^N}{c_1M_1}$. Since $\frac{\ell_*^N}{M_1}=\frac1{F_\infty b_*(M_1)}$, the assertion follows.
\end{proof}

Next, we determine the growth of the total mass $M$ and show that almost all of it is contained in a small ball. The exponent $\vartheta$ is chosen such that $b_*(\sigma^{-\vartheta})$ is of order $\sigma^{-\frac1{p-1}}$, which is the height that we expect.

\begin{Lemma}\label{lem:mass}
Let $p<2$.
\begin{enumerate}[(i)]
\item There are $c_1,c_2>0$ such that $c_1\sigma(t)^{-\vartheta}\le M(t)\le c_2\sigma(t)^{-\vartheta}$ for $t$ close to $T$.
\item For all $\eps,\eta\in(0,1)$ we have $U(R,t)\ge(1-\eps)M(t)$ with $R^N=\eta\sigma(t)^{1-\vartheta}$ for $t$ close to $T$.
\end{enumerate}
\end{Lemma}

\begin{proof}
All statements hold for $t$ close to $T$. By \eqref{Mprime}, the upper bound in \eqref{rate} and \eqref{KM},
\begin{equation}\label{Mup}
M'\le\bar hK^{p-1}M\le c_3\min\big\{\sigma^{-1},M^{\frac1\vartheta}\big\}M .
\end{equation}
Since $M(t)\to\infty$ as $t\to T$, an integration of $M'\le c_3M^{1+\frac1\vartheta}$ over $(t,T)$ gives the lower bound in (i).

For the upper bound in (i), we have to know how much mass a ball can contain at the time $t$. We claim that
\begin{equation}\label{ball}
U(R,t)\le c_4\max\big\{\sigma(t)^{-1}R^N,\sigma(t)^{-\vartheta}\big\}\qquad\text{for all }R>0 .
\end{equation}
The reason is that a larger mass would contract and lead to blow-up before the time $T$. Let $M_1:=U(R,t)$, and let $c_0=c_0(1)$ be the constant in Lemma \ref{lem:contract}. If $c_0\big(\frac{R^N}{M_1}+\frac1{b_*(M_1)}\big)>\frac12\sigma(t)$, then $M_1\le c_5\sigma(t)^{-1}R^N$ or $b_*(M_1)\le c_5\sigma(t)^{-1}$. In the second case, $M_1=F_\infty b_*(M_1)^{\frac\gamma2}\le c_6\sigma(t)^{-\frac\gamma2}\le c_6\sigma(t)^{-\vartheta}$. Otherwise, we can apply Lemma \ref{lem:contract} with $\eps=1$ at the time $s:=t+\frac12\sigma(t)$. By \eqref{FQ} and \eqref{star}, we obtain with $B:=b_*(M_1)$
\[
U(r,s)\ge M_1\min\Big\{\frac r{2z_*\ell_*(M_1)},1\Big\}^N\ge aB\min\big\{r,B^{\frac{m-2}2}\big\}^N,
\]
where $a>0$ does not depend on $t$ and $R$. Lemma \ref{lem:up} gives $\frac12\sigma(t)=T-s\le c_7B^{1-p}$, and hence $M_1=F_\infty B^{\frac\gamma2}\le c_8\sigma(t)^{-\vartheta}$. This proves \eqref{ball}.

Now let $R^N=\sigma(t)^{1-\vartheta}$. By \eqref{ball} and \eqref{mono}, $U(R,t)\le c_4\sigma^{-\vartheta}$ and $u(R,t)\le Nc_4\sigma^{-1}$. We split the integral in \eqref{Mprime} at $R$ and obtain
\[
M'\le\bar h\big(K^{p-1}U(R,t)+u(R,t)^{p-1}M\big)\le c_9\sigma^{-1-\vartheta}+c_9\sigma^{1-p}M .
\]
Since $p<2$, the function $\sigma^{1-p}$ is integrable near $T$, and Gronwall's inequality gives the upper bound in (i).

It remains to prove (ii). The idea is that the mass outside a small ball grows slowly, while the total mass tends to infinity. Let $\Lambda>1$ and $t_1<T$. We put $\sigma_1:=\sigma(t_1)$, $s_1:=T-\Lambda\sigma_1$, $R^N:=\eta\sigma_1^{1-\vartheta}$ and
\[
E(t):=\frac2R\int_{R/2}^R\big(M(t)-U(r,t)\big)\,dr .
\]
If $t_1$ is close to $T$, then \eqref{ball} and \eqref{mono} give $u(\frac R2,t)\le c_{10}\sigma_1^{-1}$ for $t\in[s_1,t_1]$, where $c_{10}$ depends on $\eta$, but not on $\Lambda$ and $t_1$. By \eqref{Mprime} and \eqref{mass},
\[
M'-U_t\le-r^{N-1}(u^m)_r+h\int_r^\infty s^{N-1}u^p\,ds .
\]
We take the average over $r\in(\frac R2,R)$. Since $u$ is nonincreasing in $r$, we obtain
\begin{align*}
E'&\le2R^{N-2}u\big(\tfrac R2,t\big)^m+\bar hu\big(\tfrac R2,t\big)^{p-1}E\\
&\le c_{11}R^{N-2}\sigma_1^{-m}+c_{11}\sigma_1^{1-p}E,\qquad s_1<t<t_1,
\end{align*}
and hence
\[
E(t_1)\le\exp\big(c_{11}\Lambda\sigma_1^{2-p}\big)\Big[M(s_1)+c_{11}\Lambda R^{N-2}\sigma_1^{1-m}\Big].
\]
By (i), $M(s_1)\le c_{12}\Lambda^{-\vartheta}M(t_1)$. Moreover, $R^{N-2}\sigma_1^{1-m}=\eta^{\frac{N-2}N}\sigma_1^{-\vartheta+\frac{2\vartheta-\gamma}N}$ and $2\vartheta>\gamma$. Hence we can first choose $\Lambda$ large and then $\sigma_1$ small such that $E(t_1)\le\eps M(t_1)$. Since $M-U$ is nonincreasing in $r$, we have $M(t_1)-U(R,t_1)\le E(t_1)$, and (ii) follows.
\end{proof}

With these two lemmas we can compare $u(\cdot,t)$ with the stationary solution with the mass $M(t)$ and complete the proof of Theorem \ref{thm:3}.

\begin{proof}[Proof of Theorem \ref{thm:3} \textup{(ii)}]
First, we show that for every $\eps\in(0,1)$, all $t$ close to $T$ and all $r>0$
\begin{equation}\label{profile}
(1-\eps)\,\Phi\Big(\frac r{(1+\eps)\ell_*(M(t))}\Big)\le\frac{U(r,t)}{M(t)}\le(1+\eps)\,\Phi\Big(\frac r{(1-\eps)\ell_*(M(t))}\Big).
\end{equation}

For the lower bound in \eqref{profile}, we combine the two lemmas. Let $\eps'\in(0,\frac12)$ and $\eta\in(0,1)$. For $t$ close to $T$ let $t_1<t$ be such that $\sigma(t_1)=(1+\eps')\sigma(t)$, and put $M_1:=(1-\eps')M(t_1)$. By Lemma \ref{lem:mass}, $U(R,t_1)\ge M_1$ with $R^N=\eta\sigma(t_1)^{1-\vartheta}$, and
\[
\frac{R^N}{M_1}\le c_1\eta\sigma(t),\qquad\frac1{b_*(M_1)}=\Big(\frac{F_\infty}{M_1}\Big)^{\frac2\gamma}\le c_1\sigma(t)^{\frac1{p-1}},
\]
where $c_1$ does not depend on $\eps'$, $\eta$ and $t$. Since $\frac1{p-1}>1$, we can choose first $\eta$ small and then $t$ close to $T$, depending on $\eps'$, such that Lemma \ref{lem:contract} with $\eps'$ in place of $\eps$ can be applied at the time $t=t_1+\eps'\sigma(t)$. This gives $U(r,t)\ge M_1\Phi\big(\frac r{(1+\eps')\ell_*(M_1)}\big)$. By \eqref{Mup}, $M(t)\le(1+\eps')^{c_2}M(t_1)$ with a constant $c_2$ which does not depend on $\eps'$ and $t$. Hence $\frac{M_1}{M(t)}$ and $\frac{\ell_*(M_1)}{\ell_*(M(t))}$ are arbitrarily close to $1$ if $\eps'$ is small, and the lower bound follows.

For the upper bound in \eqref{profile}, we need a supersolution. We use the functions from the proof of Lemma \ref{lem:contract} again, but now with a length which is smaller than that of the stationary solution and increases in time. Let $\eps'\in(0,\frac12)$, and let $\xi_1\in(0,z_*)$ be such that $\Phi(\xi_1)=\frac1{1+\eps'}$. For $t$ close to $T$ we put $M_1:=(1+\eps')M(t)$, $b_1:=b_*(M_1)$ and $\ell_1:=\ell_*(M_1)$. The constants $c_3,c_4,c_5$ below depend on $\eps'$, but not on $t$. Let
\[
W(r,s):=M_1\Phi(\xi),\qquad\xi=\frac r{\ell(s)},\qquad\ell(s):=(1-\eps')\ell_1e^{-c_4b_1(t-s)}
\]
for $0<r<\xi_1\ell(s)$ and $t_2<s<t$, where $t_2$ is given by $\ell(t_2)=c_5\ell_1$ with $c_5<1-\eps'$. Since $b_1\to\infty$ as $t\to T$, we have $t_2\to T$. We use \eqref{family}. Since $\ell\le(1-\eps')\ell_1$, we have $b\ge b_1$ and $\big(\frac{\ell_1}\ell\big)^\gamma-1\ge c_3$. By \eqref{FQ} we can choose $c_4$ such that $c_4\xi^N\le\frac12\chi c_3F(\xi)$ on $[0,z_*]$. Since $f\ge f(\xi_1)>0$ on $[0,\xi_1]$ and $Q\le F$, it follows that
\[
W_s-r^{N-1}(w^m)_r-\chi wW-h\int_0^r\zeta^{N-1}w^p\,d\zeta\ge b^2\ell^NF(\xi)\Big[\tfrac12\chi c_3f(\xi_1)-\bar hb^{p-2}\Big].
\]
This is positive for $t$ close to $T$, since $p<2$ and $b\ge b_1$. Hence $w$ is a supersolution. For $r=\xi_1\ell(s)$ we have $W=M(t)\ge M(s)\ge U$. Since $F(\xi)\ge f(\xi_1)\frac{\xi^N}N$ on $[0,\xi_1]$, we also have $W(r,t_2)\ge b_1f(\xi_1)c_5^{-N}\frac{r^N}N$, while \eqref{KM} gives $K(t_2)\le c_6M(t_2)^{\frac2\gamma}\le c_6M(t)^{\frac2\gamma}\le c_7b_1$. Thus we can choose $c_5$ such that $W(r,t_2)\ge K(t_2)\frac{r^N}N\ge U(r,t_2)$. Proposition \ref{prop:comp} yields
\[
U(r,t)\le(1+\eps')M(t)\,\Phi\Big(\frac r{(1-\eps')\ell_1}\Big)
\]
for $r<\xi_1\ell(t)$. For $r\ge\xi_1\ell(t)$ this is trivial, since the right-hand side is at least $M(t)$. Since $\frac{\ell_1}{\ell_*(M(t))}$ is close to $1$ if $\eps'$ is small, the upper bound follows.

Next, we derive the convergence of the profile from \eqref{profile}. We put $\hat b(t):=b_*(M(t))$, $\hat\ell(t):=\ell_*(M(t))$ and $g_t(r):=\hat b(t)^{-1}u(\hat\ell(t)r,t)$. Since $M=F_\infty\hat b\hat\ell^N$, the mass function of $g_t$ is $F_\infty\frac{U(\hat\ell(t)r,t)}{M(t)}$, and by \eqref{profile} it converges to $F$ uniformly as $t\to T$. As functions of $r^N$ these mass functions are concave. Hence $g_t(r)\to f(r)$ for every $r>0$. Moreover, \eqref{profile} and \eqref{mono} give $\limsup_{t\to T}\frac{K(t)}{\hat b(t)}\le1=f(0)$. Since $g_t$ is nonincreasing and $f$ is continuous with compact support, we conclude that $g_t\to f$ uniformly and $\frac{K(t)}{\hat b(t)}\to1$. This implies the second assertion in (ii).

Finally, we determine the growth of the height $\hat b$. Since $\int_0^\infty r^{N-1}g_t\,dr=F_\infty$ for all $t$ and $g_t\to f$, we also have
\[
\int_0^\infty r^{N-1}|g_t-f|\,dr\to0\qquad\text{and}\qquad\int_0^\infty r^{N-1}g_t^p\,dr\to Q_\infty .
\]
By \eqref{Mprime},
\[
M'=h(t)\hat b^p\hat\ell^N\int_0^\infty r^{N-1}g_t^p\,dr=(1+o(1))\,h(T)\frac{Q_\infty}{F_\infty}\hat b^{p-1}M ,
\]
and hence $\hat b'=\frac2\gamma\hat b\frac{M'}M=(1+o(1))c_*h(T)\hat b^p$ as $t\to T$. An integration over $(t,T)$ gives
\[
\hat b(t)^{1-p}=(1+o(1))(p-1)c_*h(T)(T-t).
\]
Since $\frac{K(t)}{\hat b(t)}\to1$, this proves the first assertion in (ii).
\end{proof}

\section{Conclusions}\label{sec:concl}

In this paper, we have studied how the aggregation changes the effect of a time-dependent source in the Keller--Segel equation \eqref{P}, where the solutions are radially symmetric and nonincreasing in $|x|$. The answer depends on whether the aggregation can cause blow-up by itself. For $m>2-\frac2N$ it cannot, but it keeps small solutions from spreading. Therefore, all solutions blow up in finite time if and only if $\int_0^\infty h(t)\,dt=\infty$, and this condition is the same for every $p>1$. For $m\le2-\frac2N$ small solutions spread as in the case $\chi=0$, and the condition on $h$ is the same as in this case.

For a population of cells, $h(t)u^{p-1}$ is the growth rate per cell. If $p$ is large, then this rate is very small at low density, and without aggregation a small population can spread before the growth has an effect. Theorem \ref{thm:1} shows that for $m>2-\frac2N$ the attraction between the cells prevents this. Hence even such a weak growth leads to blow-up if the integral of $h$ is infinite, no matter how small the initial mass is.

For $m>2-\frac2N$ and $1<p<m+\frac2N$ we have also determined the blow-up rate. If $p<2$, then the rescaled solutions converge to a stationary solution of the equation without the source, which also determines the exact constant in the rate. All proofs are based on a comparison principle for the mass function. We have compared the solutions with stationary solutions and Barenblatt solutions in which one parameter depends on time, and this reduces the problem to an ordinary differential equation for the parameter.

Some questions remain open. Our method needs the radial symmetry of the solutions, and it would be interesting to know whether the results hold without it. For $p\ge m+\frac2N$ a large maximum of $u$ does not require a large mass, and the proof of the upper bound in \eqref{rate} does not apply. For $2\le p<m+\frac2N$ we know the blow-up rate by Theorem \ref{thm:3}, but not the exact constant and the blow-up profile.

\section*{Acknowledgments}
This work was supported by a Global - Learning \& Academic research institution for Master’s·PhD students, and Postdocs(G-LAMP) Program of the National Research Foundation of Korea (NRF) grant funded by the Ministry of Education(No. RS-2025-25442252).

\section*{Conflicts of Interest}

The author declares no conflicts of interest.

\section*{Data Availability Statement}

Data sharing is not applicable to this article as no datasets were generated or analyzed during the current study.

\section*{Declaration of generative AI}
In this work, the author used generative AI tools to edit the manuscript for readability, including sentence-level rewording, tightening of prose, and checking consistency of notation and terminology across sections. After using this tool, the author reviewed and edited the content as needed and takes full responsibility for the content of the published article. All AI-assisted edits were reviewed against the original drafts and no proof step or mathematical claim was introduced by an AI tool.

\end{document}